\documentclass[reqno]{amsart}

\usepackage{amsfonts}
\usepackage{amssymb}

\usepackage{amscd}
\usepackage{pictexwd,dcpic}
\usepackage{graphicx}
\usepackage{tikz}
\usepackage{fullpage}
\usepackage{hyperref}
\hypersetup{
    colorlinks=true,
    linkcolor=blue,
    filecolor=magenta,
    urlcolor=cyan,
    citecolor=cyan,}
\usepackage[nameinlink,capitalize]{cleveref}
\usepackage{enumitem}

\title{On trace ideals and annihilators}

\author{Matthew Weaver}
\address{School of Mathematical and Statistical Sciences, Arizona State University, Wexler Hall, Tempe AZ 85281}
\email{matthew.j.weaver@asu.edu}

\date{}	

\newtheorem{thmx}{Theorem}

\newtheorem{thm}{Theorem}[section]
\newtheorem*{thm-nonum}{Theorem}

\newtheorem{prop}[thm]{Proposition}
\newtheorem{lemma}[thm]{Lemma}
\newtheorem{cor}[thm]{Corollary}
\numberwithin{equation}{section}

\theoremstyle{definition}
\newtheorem{rem}[thm]{Remark}

\newtheorem{defn}[thm]{Definition}
\newtheorem{quest}[thm]{Question}
\newtheorem{ex}[thm]{Example}

\Crefname{cor}{Corollary}{Corollaries}
\Crefname{ex}{Example}{Examples}
\Crefname{lemma}{Lemma}{Lemmas}
\Crefname{prop}{Proposition}{Propositions}
\Crefname{thm}{Theorem}{Theorems}
\Crefname{thmx}{Theorem}{Theorems}
\Crefname{rem}{Remark}{Remarks}
\Crefname{defn}{Definition}{Definitions}

\def\c{\mathfrak{c}}

\def\I{\mathcal{I}}

\def\m{\mathfrak{m}}

\def\p{\mathfrak{p}}

\def\ann{\mathop{\rm Ann}}
\def\ass{\mathop{\rm Ass}}

\def\dim{\mathop{\rm dim}}
\def\depth{\mathop{\rm depth}}

\def\End{\mathop{\rm End}}

\def\grade{\mathop{\rm grade}}
\def\im{\mathop{\rm im}}

\def\soc{\mathop{\rm Soc}}
\def\spec{\mathop{\rm Spec}}

\def\syz{\mathop{\rm syz}}

\def\Ext{\mathrm {Ext}}
\def\Hom{\mathrm {Hom}}

\def\tr{\mathrm {tr}}
\def\res{\mathrm {res}}
\def\ftr{\mathrm {ftr}}

\usepackage[all]{xy}

\usepackage{nicematrix}

\begin{document}


\begin{abstract}
For $R$ a Noetherian local ring and $M$ a finitely generated $R$-module, we study when the trace ideal $\tr(M)$ coincides with the double annihilator of $M$. A recent result of Lindo and Pande \cite{LP22} asserts this is guaranteed if $R$ is Artinian and Gorenstein, and we begin by providing a partial converse to this statement. Moreover, we show that the Gorenstein condition can be removed by taking trace submodules of the canonical module. Additionally, for Artinian rings, we show that the canonical trace ideal $\tr(\omega)$ controls the distance between a trace ideal and the double annihilator, allowing one to reinterpret the residue of Herzog, Hibi, and Stamate \cite{HHS19} in terms of faithful modules. Finally, we introduce the faithful trace of a Cohen--Macaulay local ring, and show that it detects singularities the canonical trace misses in higher dimension.
\end{abstract}

\maketitle


\section{Introduction}

Given a Noetherian ring $R$ and a finitely generated $R$-module $M$, the \textit{trace ideal} of $M$ is $\tr(M) = \sum \varphi(M)$ where the summation ranges over all $\varphi \in \Hom_R(M,R)$. This construction is a classical notion, and since the 1960s these ideals have been shown to measure a module's projectivity and other intrinsic homological information \cite{AG60, FHP87, Whitehead80}. In more recent years they have gained renewed attention for their connections to rigidity and particular cases of the Auslander--Reiten conjecture \cite{Lindo17, Lindo22}, as well as birational extensions and the Gorenstein property \cite{DL24,GIK20,KT19}. In particular, trace ideals have been used to characterize rings that are close to Gorenstein \cite{DKT21,HHS19}.

At its simplest, $\tr(M)$ is a way to associate an ideal to a module $M$. As the annihilator $\ann_R M$ is another such way, there is a natural connection between the two. By linearity, one always has $\ann_R M \subseteq \ann_R \tr(M)$, or equivalently $\tr(M) \subseteq \ann_R \ann_R M$ for any module $M$. As such, a natural question is to determine for which modules this containment is an equality. Realizing a trace ideal as a double annihilator is particularly advantageous. Indeed, a priori, $\tr(M)$ depends on every homomorphism $\varphi:\, M\rightarrow R$, whereas $\ann_R \ann_R M$ depends only on $M$. It is easily shown, for instance, that $\tr(M) = \ann_R \ann_R M$ when $M$ is cyclic or if $M$ has a free summand \cite{Lindo17,LP22}, however this list is far from conclusive. 

It is interesting to note that conditions on the ring can also force this condition. In \cite{LP22}, Lindo and Pande show that if $R$ is an Artinian Gorenstein local ring, then $\tr(M) = \ann_R \ann_R M$ for every finitely generated module $M$. As they also show that trace ideals may be used to characterize this class of rings, a natural question is whether the converse holds. Our first result shows that a converse nearly holds, with the exception of one notable class of rings.

\begin{thmx}\label{main result A}
Let $(R,\m)$ be a Noetherian local ring. We have $\tr(M) = \ann_R \ann_R M$ for every finitely generated $R$-module $M$ if and only if $R$ is an Artinian Gorenstein ring or a discrete valuation ring.
\end{thmx}

The proof of \Cref{main result A} uses elementary techniques, however its statement raises two questions that are the main subject of the paper. 
First, as both outcomes above are Gorenstein rings, we ask whether a more general statement holds with a canonical module $\omega$ in place of $R$. Here we consider \textit{trace submodules} $\tr_\omega(M)$ in place of trace ideals. Second, in dimension zero, \Cref{main result A} shows that $\tr(M) = \ann_R \ann_R M$ for every finitely generated $M$ if and only if $R$ is Gorenstein. Thus we also ask how the distance between $\tr(M)$ and $\ann_R \ann_R M$ can measure the distance from the Gorenstein property for Artinian rings. Moreover, how does this compare to other Gorenstein invariants, such as the type or the residue, and how does it behave for \textit{nearly} Gorenstein rings? 

We begin with the first question above. Similar to the notion of trace ideals, we have the notion of \textit{trace modules}, again generated by all homomorphic images. Namely, for $R$-modules $M$ and $N$, we write
$\tr_N(M) = \sum \varphi(M) \subseteq N$, where the sum ranges over all
$\varphi \in \Hom_R(M,N)$. For $\omega$ a canonical module of $R$, one always has $\tr_\omega(M) \subseteq 0 :_\omega \ann_R M$ which we write as $\ann_\omega \ann_R M$. Without the Gorenstein condition, we achieve a similar result.

\begin{thmx}\label{main result B}
Let $(R,\m)$ be a Cohen--Macaulay local ring with canonical module $\omega$. We have $\tr_\omega(M) = \ann_\omega \ann_R M$ for every finitely generated $R$-module $M$ if and only if $R$ is Artinian or a discrete valuation ring. 
\end{thmx}

Thus, in a sense, the Gorenstein condition in \Cref{main result A} is the cost of measuring traces in $R$ rather than in $\omega$. It is then interesting to ask how trace ideals and modules measure the defect when $R$ is not Gorenstein, which leads to the second question. When $R$ is Artinian but not necessarily Gorenstein, \Cref{main result A} shows that $\tr(M)$ and $\ann_R\ann_R M$ do not necessarily agree. However, we show their difference is controlled by the trace ideal of the canonical module $E = E_R(k)$.

\begin{thmx}\label{main result C}
Let $(R,\m,k)$ be an Artinian local ring with $E=E_R(k)$, the injective hull of the residue field. For every finitely generated $R$-module $M$ we have 
$$\tr(E)(\mathrm{Ann}_R \, \mathrm{Ann}_R M)\subseteq \tr(M) \subseteq \mathrm{Ann}_R \, \mathrm{Ann}_R M.$$
Moreover, $\tr(E)$ is the largest ideal for which the first containment holds for all finitely generated modules.
\end{thmx}

Thus even if $R$ is not Gorenstein, every trace ideal $\tr(M)$ is still tightly contained within the double annihilator $\ann_R \ann_R M$. Moreover, \Cref{main result C} also shows that this containment is tight over rings that are close to Gorenstein, in particular rings which are \textit{nearly} Gorenstein in the sense of \cite{HHS19}.

Taking $M$ to be faithful, \Cref{main result C} shows that $\tr(E)$ is the smallest trace ideal among all faithful modules. Consequently, the \textit{residue} $\res(R) = \lambda(R/\tr(E))$ of \cite{HHS19} is the largest value of $\lambda(R/\tr(M))$ for all such $M$. With this, we introduce the \textit{faithful trace} of a local ring $R$, see \Cref{faithful trace defn}. In dimension zero, $\ftr(R)$ coincides with the canonical trace $\tr(E)$, which measures the failure of the Gorenstein property. Along these lines, we obtain a higher dimensional analogue of \Cref{main result A} through this ideal.

\begin{thmx}\label{main result D}
For $(R,\m)$ a Cohen--Macaulay local ring, we have $\ftr(R) = R$ if and only if $R$ is Artinian Gorenstein or $R$ is a regular local ring.  
\end{thmx}

As regular local rings of dimension one are exactly discrete valuation rings, we note that \Cref{main result D} recovers the conditions in \Cref{main result A}. Moreover, as noted in dimension zero, we have $\ftr(R) = \tr(E)$ for $E=E_R(k)$. Thus \Cref{main result D} suggests that, in higher dimensions, the faithful trace detects singularities that the canonical trace alone does not. We note that a similar construction was studied by P\'erez and R.G. \cite{PRG21}, and we compare the two notions, see \Cref{PRG remark}.  

We briefly describe how this paper is organized. In \Cref{First Section} we study the containment $\tr(M) \subseteq \ann_R \ann_R M$ and give necessary and sufficient conditions on $R$ for this to be an equality for all finitely generated $M$. In \Cref{Canonical trace submodules section} we consider trace submodules of the canonical module of $R$ and relate them to double annihilators, for instance if $R$ is not Gorenstein. Lastly, in \Cref{Faithful section} we compare the difference between $\tr(M)$ and $\ann_R \ann_R M$ with the distance of $R$ from the Gorenstein property under a handful of metrics, namely the type and the \textit{residue} of $R$ \cite{HHS19}. With this, and restricting to faithful modules, we introduce the \textit{faithful trace} of $R$ and use it to characterize properties of the ring. We conclude with a handful of questions on possible extensions and generalizations of the notions presented here.


\section{Trace ideals and the annihilator property}\label{First Section}

We begin with the comparison between trace ideals and annihilators. Notice that $\ann_R M \subseteq \ann_R \tr(M)$, or equivalently $\tr(M) \subseteq \ann_R \ann_R M$ for any $M$. Hence we first ask when this latter containment is an equality and when a trace ideal may be realized as a double annihilator. As $\tr(M)$ is constructed from the images of all homomorphisms $\varphi\in \Hom_R(M,R)$, this description is desirable as $\ann_R \ann_R M$ is typically easier to compute and relates more readily to homological information on $M$.

We note that there is a readily available class of modules satisfying this property. From the isomorphism $\Hom_R(R/I,R) \cong \ann_R I$, it easily follows that $\tr(R/I) =\ann_R I$ for any $R$-ideal $I$. In particular, for any cyclic $R$-module $M=Rx$, letting $I = \ann_R x$ shows that $\tr(M) = \ann_R \ann_R M$, see also \cite[2.4]{LP22}. Hence it is a general question which conditions on $M$ ensure that the containment $\tr(M) \subseteq \ann_R \ann_R M$ is an equality, or equivalently when $\tr(M)$ and $\tr(R/ \ann_R M)$ coincide. Alternatively, such conditions may be available from the ring itself.

\begin{prop}[{\cite[3.3]{LP22}}]\label{LP Prop double annihilator}
If $R$ is an Artinian Gorenstein local ring, then $\tr(M) =\ann_R \ann_R M$ for every finitely generated $R$-module $M$.  
\end{prop}

With this, trace ideals over Artinian Gorenstein rings are as simple as possible in a sense. This is to be expected as all finitely generated modules over these rings are reflexive, hence the dual $\Hom_R(M,R)$ defining $\tr(M)$ is well behaved. It is also shown in \cite{LP22} that trace ideals characterize this class of rings.

\begin{thm}[{\cite[3.4]{LP22}}]\label{LP Theorem every ideal a trace ideal}
A local ring $R$ is Artinian and Gorenstein if and only if every $R$-ideal is a trace ideal.    
\end{thm}

It is well known that an ideal $I$ is a trace ideal if and only if it is its own trace ideal, i.e. $I= \tr(I)$ \cite[2.8(iv)]{Lindo17}. Moreover, recall that an Artinian local ring is Gorenstein if and only if $I = \ann_R \ann_R I$ for every $R$-ideal $I$ \cite[3.2.15]{BH93}. Thus \Cref{LP Theorem every ideal a trace ideal} may be interpreted to say $R$ is Artinian and Gorenstein if and only if $I = \tr(I)$ for every $R$-ideal $I$, in which case $\tr(I) = \ann_R \ann_R I$ as well. As such, it is curious if the condition that $\tr(M) =\ann_R \ann_R M$ for all modules also captures this property.

\begin{thm}\label{double annihilator thm} Let $(R,\m)$ be a Noetherian local ring. The following are equivalent:
\begin{itemize}
    \item[{\rm (a)}] $\tr(M) = \ann_R \ann_R M$ for every finitely generated $R$-module $M$,

    \item[{\rm (b)}] $\tr(\m) = \ann_R \ann_R \m$ and $\tr(N) = \ann_R \ann_R N$ for every $N= R/I\oplus R/J$ for $R$-ideals $I$, $J$,

    \item[{\rm (c)}] $R$ is either an Artinian Gorenstein ring or a discrete valuation ring.
\end{itemize}
\end{thm}

\begin{proof}
It is clear that (a) implies (b). To show that (b) implies (c), we first show that the assumptions of (b) imply the zero ideal is irreducible. Notice that for ideals $I$ and $J$ with $N= R/I\oplus R/J$, we have $\ann_R \ann_R N = \ann_R (I\cap J)$. Moreover, by \cite[2.8(ii)]{Lindo17} and \cite[2.4]{LP22} we also have $\tr(N) = \ann_R I + \ann_R J$. Hence (b) shows that $\ann_R I + \ann_R J = \ann_R (I\cap J)$ for any $R$-ideals $I$ and $J$. Thus if $I\cap J =0$, then $\ann_R I + \ann_R J$ is the unit ideal, and so either $\ann_R I =R$ or $\ann_R J =R$, as $R$ is local. In other words, if $I\cap J =0$ then either $I=0$ or $J=0$, and so $0$ is indeed irreducible. In particular, it follows that $0$ is a primary ideal \cite[7.12]{AM}. As such, $R$ has a unique associated prime, $\ass R = \{\p\}$ where $\p = \sqrt{0}$, the nilradical.

 We now consider two cases. First suppose that $\depth R=0$, and so $\p=\m$. Thus $\m$ is the only associated prime and hence the only minimal prime of $R$, and so it follows that $\dim R =0$, i.e. $R$ is Artinian. With this, and since $I\cap J \neq 0$ for all nonzero ideals $I$ and $J$, it follows that $R$ is Gorenstein \cite[3.2.15]{BH93}. 
 Now suppose that $\depth R \geq 1$, and so $\p \neq \m$. Since $\m$ contains a regular element, we have $\ann_R \m =0$. Thus from the assumptions of (b), we have $\tr(\m) = \ann_R \ann_R \m = R$. Thus from \cite[2.8(iii)]{Lindo17}, it follows that $\m$ has a free summand. However, an ideal has a free summand if and only if it is principally generated by a regular element. Indeed, if $\m = Rx \oplus I$ for $x$ regular and $I$ a subideal, then $xI \subseteq Rx \cap I =0$, hence $I=0$ as $x$ is regular, and so $\m=Rx$. Thus $\m$ is a principal ideal generated by a regular element, hence $R$ is a regular local ring of dimension one, i.e. a discrete valuation ring.


Finally, we show that (c) implies (a). If $R$ is Artinian Gorenstein, the result follows from \Cref{LP Prop double annihilator}, hence we may assume that $R$ is a discrete valuation ring. From the structure theorem for finitely generated modules over these rings, for any $M$ we may write $M =R^n \oplus N$ where $N$ is torsion. If $n>0$, then $\ann_R \ann_R M = \ann_R 0 =R$ and, since $M$ has a free summand, we also have $\tr(M) =R$ by \cite[2.8(iii)]{Lindo17}. If $n=0$, then $M$ is torsion and hence annihilated by a regular element, and so $\ann_R \ann_R M = 0$. Moreover, since $M$ is torsion, we have $\grade M >0$ and so $\Hom_R(M,R) =0$ \cite[1.2.11]{BH93}, hence $\tr(M) =0$ as well.
\end{proof}

Although the converse to \Cref{LP Prop double annihilator} does not hold exactly, the list of rings with this property is rather short. However, if $R$ is assumed to be Artinian, \Cref{double annihilator thm} does show that $R$ is Gorenstein if and only if $\tr(M) = \ann_R \ann_R M$ for every finitely generated $R$-module $M$. In particular, combining this observation with \Cref{LP Theorem every ideal a trace ideal}, \cite[2.8(iv)]{Lindo17}, and \cite[3.2.15]{BH93}, we have the following.

\begin{cor}\label{Artinian annihilators and Gorenstein}
Let $R$ be an Artinian local ring. The following are equivalent:
\begin{itemize}
    \item[{\rm (a)}] $R$ is Gorenstein,

    \item[{\rm (b)}] $\tr(I)=I$ for every $R$-ideal $I$,

    \item[{\rm (c)}] $I = \ann_R \ann_R I$ for every $R$-ideal $I$,

    \item[{\rm (d)}] $\tr(M) = \ann_R \ann_R M$ for every finitely generated $R$-module $M$.
\end{itemize}
\end{cor}

Thus item (d) above is, in a sense, the extension of the double annihilator condition for ideals in \cite[3.2.15]{BH93} to modules. With this observation, a natural question is whether this condition can be weakened to $\tr (I) = \ann_R \ann_R I$ for every $R$-ideal $I$, in light of parts (b) and (c). However, this condition alone is insufficient.

\begin{ex}
Let $R=k[x,y]/(x,y)^2$ with maximal ideal $\m=(x,y)/(x,y)^2$. We claim that $\tr(I) = \ann_R \ann_R I$ for every $R$-ideal $I$. This is clear if $I=0$ or $I=R$, so we may assume that $I$ is a nonzero proper ideal. Now since $I$ is proper, we have $I\subseteq \m = \ann_R \m = \soc(R)$. Thus we have $\m=\ann_R \m \subseteq \ann_R I$, and so $\ann_R I =\m$, as $I$ is nonzero. Thus $\ann_R \ann_R I = \ann_R \m = \m$. 

Additionally, since $\m I =0$, it follows that $I \cong k^{\mu(I)}$ where $\mu(I)$ denotes the minimal number of generators of $I$. Hence by \cite[2.8(ii)]{Lindo17}, we have $\tr(I) = \tr(k)$. Moreover, since $k\cong R/\m$ is cyclic, by \cite[2.4]{LP22} we have $\tr(k) = \ann_R \ann_R k = \ann_R \m = \m$. Therefore we have $\tr(I) = \m$ as well, and so $\tr (I) = \ann_R \ann_R I$ for every $R$-ideal $I$. However, $R$ is not Gorenstein as $\dim_k \soc(R) =2$.
\end{ex}


\section{Trace submodules and canonical modules}\label{Canonical trace submodules section}

Since both outcomes of \Cref{double annihilator thm} are Gorenstein rings, we ask if one can alter the annihilator condition when $R$ is not Gorenstein. In this setting, the natural replacement for $R$ is a canonical module $\omega$ as the target of the duality $\Hom_R(-,\omega)$ when constructing the trace. With this in mind, we begin by recalling the notion of a trace submodule.

\begin{defn}
Let $R$ be a Noetherian ring and let $M$ and $N$ be $R$-modules. The \textit{trace module} of $M$ in $N$ is $\tr_N(M) = \sum \varphi(M)$, where the sum ranges over all $\varphi \in \Hom_R(M,N)$. 
\end{defn}

Notice that $\tr_N(M)$ is a submodule of $N$, and taking $N=R$ yields the trace ideal $\tr_R(M) = \tr(M)$. Throughout this section we consider trace submodules $\tr_\omega (M)$ within a canonical module $\omega$. In light of \Cref{double annihilator thm}, we ask how the condition that $\tr_\omega(M) = \ann_\omega \ann_R M$ for every finitely generated $R$-module $M$ characterizes the ring $R$, where we write $\ann_\omega I = 0:_\omega I$ for an $R$-ideal $I$. Notice that both $\tr_\omega(M)$ and  $\ann_\omega \ann_R M$ are submodules of $\omega$, and clearly $\ann_R M \subseteq \ann_R \tr_\omega(M)$. Hence we always have the containment $\tr_\omega(M) \subseteq \ann_\omega \ann_R M$. We begin with a short example, which shows that this containment can be strict outside of low dimension.

\begin{prop}\label{dim 2 prop}
Let $(R,\m)$ be a local Cohen--Macaulay ring with $\dim R\geq 2$ and canonical module $\omega$. Then $\tr_\omega(\m) = \m \omega$.    
\end{prop}

\begin{proof}
Write $k=R/\m$ to denote the residue field. Applying the functor $\Hom_R(-,\omega)$ to the short exact sequence $0 \rightarrow \m \rightarrow R \rightarrow k \rightarrow 0$ and passing to the induced long exact sequence yields
$$0\rightarrow \Hom_R(k,\omega) \rightarrow \Hom_R(R,\omega) \cong \omega \rightarrow \Hom_R(\m,\omega)\rightarrow \Ext^1_R(k,\omega)\rightarrow \cdots$$
Recall that $\omega$ is maximal Cohen--Macaulay \cite[3.3.1]{BH93}, and so $\depth \omega \geq 2$. Thus 
$\Hom_R(k,\omega) = \Ext^1_R(k,\omega) = 0$ \cite[1.2.8]{BH93}, and so $\omega \cong \Hom_R(\m, \omega)$. Hence for any $\varphi \in \Hom_R(\m, \omega)$, there is some $w\in\omega$ such that $\varphi(x) = xw$ for all $x\in \m$. With this we have 
$$\tr_\omega(\m) = \underset{\varphi \in \Hom_R(\m, \omega)}{\sum \, \,\varphi(\m)} =\sum_{w\in \omega} \m w = \m \omega,$$
and the claim follows.
\end{proof}

\begin{rem}\label{dim at most one}
We note that $\tr_\omega(\m) \neq \ann_\omega  \ann_R \m$ for a Cohen--Macaulay ring $R$ with $\dim R\geq 2$. As $\m$ contains a regular element, we have $\ann_R \m =0$. Hence $\ann_\omega  \ann_R \m = \omega$, and so $\tr_\omega(\m) \neq \ann_\omega  \ann_R \m$ following \Cref{dim 2 prop} and Nakayama's lemma. Thus the condition that $\tr_\omega(M) = \ann_\omega \ann_R M$ for every module $M$ can hold only if $\dim R \leq 1$, similar to the setting of \Cref{double annihilator thm}.
\end{rem}

\subsection{Artinian case}

Following \Cref{dim at most one}, the condition that $\tr_\omega(M) = \ann_\omega \ann_R M$ for all finitely generated $R$-modules $M$ can hold only if $\dim R = 0$ or $\dim R = 1$. We treat these two cases separately, beginning with the Artinian case. Recall that for $(R,\m,k)$ an Artinian local ring, a canonical module of $R$ exists and is isomorphic to $E_R(k)$, the injective hull of the residue field $k$ \cite[p. 108]{BH93}. We begin with a few key lemmas.

\begin{lemma}\label{trace annihilator artinian case}
Let $(R,\m, k)$ be an Artinian local ring and write $E= E_R(k)$. For every finitely generated $R$-module $M$ we have $\ann_R M = \ann_R \tr_E(M)$.   
\end{lemma}

\begin{proof}
As noted, one always has the containment $\ann_R M \subseteq \ann_R \tr_E(M)$, hence we need only show the reverse inclusion. Let $r\in \ann_R \tr_E(M)$ and suppose, for a contradiction, that $r\notin \ann_R M$, i.e. $rM \neq 0$. Then there exists a nonzero $y\in rM$, and so we have $\ann_R y \subseteq \m$, since $y\neq 0$. Thus there is an epimorphism $Ry \cong R/\ann_R y \twoheadrightarrow R/\m = k$. Writing $\psi$ to denote the composition $Ry \rightarrow k \hookrightarrow E$, we note that $\psi(y) \neq 0$.

Notice that since $Ry$ is a submodule of $M$ and $E$ is injective, there exists a map $\varphi : M \rightarrow E$ with $\varphi|_{Ry} = \psi$, and so $\varphi(y) = \psi(y) \neq 0$. However, $\varphi(y) \in \varphi(rM) = r\varphi(M) \subseteq r\,\tr_E(M) =0$, which is a contradiction. Thus $rM =0$, and so $r\in \ann_R M$, which gives the reverse containment. 
\end{proof}

Whereas \Cref{trace annihilator artinian case} shows the annihilators of a module $M$ and its trace module $\tr_E(M)$ agree, we also show that every submodule of $E$ coincides with its own double annihilator.

\begin{lemma}\label{Artinian own annihilator}
Let $(R,\m, k)$ be an Artinian local ring and write $E= E_R(k)$. For every submodule $N \subseteq E$ we have $N = \ann_E\, \ann_R N$.     
\end{lemma}

\begin{proof}
It is clear that $N \subseteq \ann_E \ann_R N$. Thus it suffices to compare lengths and show that $\lambda (N) = \lambda(\ann_E \ann_R N)$, as both are finite. Applying the functor $\Hom_R(-,E)$ to the inclusion $N\hookrightarrow E$ yields an epimorphism $\Hom_R(E,E) \twoheadrightarrow \Hom_R(N,E)$, as $E$ is injective. Write $N' = \Hom_R(N,E)$ and recall that $\Hom_R(E,E) \cong R$ \cite[3.2.12]{BH93}. Hence we see that $N'$ is cyclic, say $N' =Rx$ for some $x\in N'$.

Recall that Matlis duality preserves annihilators, hence $\ann_R N = \ann_R N'$ \cite[3.2.12]{BH93}. By Matlis duality once more we have
$$N \cong \Hom_R(N',E) \cong \Hom_R (R/\mathrm{Ann}_R N', E) \cong \mathrm{Ann}_E\, \mathrm{Ann}_R N' = \mathrm{Ann}_E\, \mathrm{Ann}_R N,$$
as $N'$ is cyclic and has the same annihilator as $N$. With the isomorphism above, we then have $\lambda(N) = \lambda(\ann_E\, \ann_R N)$, and so the inclusion $N \subseteq \ann_E \ann_R N$ is an equality.
\end{proof}

Combining these two lemmas, we see that Artinian rings have the annihilator property for trace modules.

\begin{cor}\label{Artinian canonical module Corollary}
Let $(R,\m, k)$ be an Artinian local ring and write $E= E_R(k)$. For every finitely generated $R$-module $M$, we have $\tr_E(M) = \ann_E \ann_R M$. 
\end{cor}

\begin{proof}
As $\tr_E(M)$ is a submodule of $E$, we have $\tr_E(M) = \ann_E \ann_R \tr_E(M)$ by \Cref{Artinian own annihilator}. Additionally, we have $\ann_R \tr_E(M) = \ann_R M$ by \Cref{trace annihilator artinian case}, and the claim follows.  
\end{proof}


\subsection{Dimension one}

Recall from \Cref{dim at most one} that the equality
$\tr_\omega(M) = \ann_\omega \ann_R M$ can hold for all finitely generated $R$-modules $M$ only if $\dim R \leq 1$. Now that the Artinian case has been handled in \Cref{Artinian canonical module Corollary}, we consider the case when $\dim R = 1$. As before, we take $R$ to be a Cohen--Macaulay local ring with canonical module $\omega$. We begin with a short lemma.

\begin{lemma}\label{Hom lemma}
Let $R$ be a ring and $I$ an $R$-ideal with $a\in I$ a non-zerodivisor. There is an isomorphism $\Hom_R(I,R) \cong (a):_R I$ given by $\varphi \mapsto \varphi(a)$.    
\end{lemma}

\begin{proof}
For any $\varphi \in \Hom_R(I,R)$ we note that $\varphi(a) \in (a):_R I$, as for any $x\in I$ we have $\varphi(a)x = \varphi(x)a$, since both $a,x\in I$. With this, it then follows that the map $\varphi \mapsto \varphi(a)$ is injective. Indeed, if $\varphi(a) =0$ then $0= \varphi(a)x = \varphi(x)a$ for any $x\in I$. However, $a$ is regular and so we have $\varphi(x) = 0$ for all $x\in I$, i.e. $\varphi$ is the zero map. For surjectivity, let $b\in  (a):_R I$ and note that for any $x\in I$, we have $bx = r_x a$ for some $r_x \in R$ depending on $x$. Moreover, since $a$ is regular, it is easily seen that $r_x$ is uniquely determined by $x$. Hence there is a well-defined map $\varphi \in \Hom_R(I,R)$ given by $\varphi:\,x\mapsto r_x$, such that $\varphi(a) = b$.
\end{proof}

\begin{prop}\label{canonical module DVR prop}
Let $(R,\m,k)$ be a local Cohen--Macaulay ring of dimension one with canonical module $\omega$. The following are equivalent:
\begin{itemize}
    \item[{\rm (a)}] $\tr_\omega(M) = \ann_\omega \ann_R M$ for every finitely generated $R$-module $M$,

    \item[{\rm (b)}] $\tr_\omega(\m) = \omega$, 

    \item[{\rm (c)}] $R$ is a discrete valuation ring.
\end{itemize}
\end{prop}

\begin{proof}
First note that, since $R$ is Cohen--Macaulay of dimension one, $\m$ contains a regular element, hence $\ann_R \m =0$. Thus (a) implies that $\tr_\omega(\m) = \ann_\omega 0 = \omega$, which is (b). Moreover, if $R$ is a discrete valuation ring, then $\omega \cong R$ and the implication (c) to (a) follows from \Cref{double annihilator thm}. Thus we need only show that (b) implies (c). Suppose that $\tr_\omega(\m) = \omega$, and note that it suffices to show that $\m$ is principal.

As previously noted, $\m$ contains a regular element, say $x$. We first claim that $x\m:_R \m = (x)$, noting that clearly $(x) \subseteq x\m:_R \m$. For the reverse containment, take an element $r \in x\m:_R \m$ and notice that, since $r\m \subseteq x\m$, for any $y\in \m$ we may write $ry = xf_y$ for a unique $f_y\in \m$, as $x$ is regular. Thus for any $\varphi \in \Hom_R(\m,\omega)$, we have $r\varphi(y) = x\varphi(f_y)$. Allowing $y\in \m$ and $\varphi \in \Hom_R(\m,\omega)$ to vary and extending linearly, it then follows that $r\tr_\omega(\m) \subseteq x\tr_\omega(\m)$. With this, and the assumptions of (b), we have the containment $r \omega \subseteq x\omega$. 

Similar to the previous argument, for any $w\in \omega$ we may write $rw = x g_w$ for some $g_w \in \omega$. As $\omega$ is maximal Cohen--Macaulay \cite[3.3.1]{BH93}, any $R$-regular element is regular on $\omega$ as well, hence $g_w$ is uniquely determined by $w$. With this, it follows easily that the map $\psi:\omega\rightarrow\omega$ given by $w\mapsto g_w$ is a well-defined $R$-linear map. Recall that $\End_R(\omega) \cong R$ \cite[3.3.11]{BH93}, hence $\psi$ is defined by multiplication by some element $t\in R$. Thus $rw = x g_w= xtw$, and so $(r-xt)w=0$ for any $w\in \omega$. However, as $\omega$ is faithful \cite[3.3.11]{BH93}, we then have $r-xt=0$. Thus $r=xt \in (x)$, and so $x\m:_R \m = (x)$ as claimed.

Now that it has been shown that $x\m:_R \m = (x)$, we next show that the containment $(x) \subseteq (x):_R \m$ is proper. Applying the functor $\Hom_R(-,R)$ to the short exact sequence $0 \rightarrow \m \rightarrow R \rightarrow k \rightarrow 0$ yields the long exact sequence
$$0\rightarrow \Hom_R(k,R) \rightarrow \Hom_R(R,R) \cong R \rightarrow \Hom_R(\m,R)\rightarrow \Ext^1_R(k,R)\rightarrow \Ext^1_R(R,R) \rightarrow \cdots$$
Now since $\depth R=1$, it follows that $\Hom_R(k,R) =0$ and $\Ext^1_R(k,R) \neq 0$ \cite[1.2.8]{BH93}. As $\Ext^1_R(R,R) =0$ as well, we have the short exact sequence
$$0\rightarrow R \rightarrow \Hom_R(\m,R)\rightarrow \Ext^1_R(k,R)\rightarrow 0.$$
By \Cref{Hom lemma} we have $\Hom_R(\m,R) \cong (x):_R \m$, and the first module in the sequence above is naturally identified with the submodule $Rx$. Thus since $\Ext^1_R(k,R) \neq 0$, we have $Rx \neq (x):_R \m$.

Combining these previous facts, we first note that since $(x) \subsetneq (x):_R \m$, there exists a ring element $c$ with $c \in \big((x):_R \m\big) \setminus (x)$. Thus $c\notin (x) = x\m:_R \m$, and so $c\m \subseteq (x)$, but also $c\m \nsubseteq x\m$. With this, there exists a $z\in \m$ with $cz \in (x) \setminus x\m$, and so $cz = ux$ with $u\notin \m$. Thus $u$ is a unit, hence $(cz) =(x)$ and so $(x) =(cz) \subseteq c\m \subseteq (x)$, from which it follows that $c\m = c(z)$. Now since $cz=ux$ with $u$ a unit and $x$ regular, it follows that $cz$ is regular as well, and so both $c$ and $z$ are regular. Thus from the equality $c\m = c(z)$, it follows that $\m=(z)$ as $c$ is regular. With this, $\m$ is principally generated by a regular element, hence $R$ is a discrete valuation ring.
\end{proof}

Combining the previous observations, we obtain the main result of this section.

\begin{thm}\label{main result}
Let $(R,\m)$ be a Cohen--Macaulay local ring with canonical module $\omega$. Then $\tr_\omega(M) = \ann_\omega \ann_R M$ for every finitely generated $R$-module $M$ if and only if $R$ is Artinian or a discrete valuation ring.
\end{thm}

\begin{proof}
As noted in \Cref{dim at most one}, if $\tr_\omega(M) = \ann_\omega \ann_R M$ for every finitely generated $R$-module $M$, then we must have $\dim R \leq 1$. Thus either $\dim R =0$, and so $R$ is Artinian, or $\dim R =1$, in which case \Cref{canonical module DVR prop} shows that $R$ is a discrete valuation ring. Conversely, if $R$ is Artinian or a discrete valuation ring, we have $\tr_\omega(M) = \ann_\omega \ann_R M$ for any finitely generated $R$-module $M$ by \Cref{Artinian canonical module Corollary} and \Cref{canonical module DVR prop}.
\end{proof}


\section{Canonical trace ideals and faithful modules}\label{Faithful section}

Whereas the previous section concerned trace submodules $\tr_\omega(M)$ of a canonical module $\omega$, in this section we consider the \textit{canonical trace ideal} $\tr(\omega)$ and its relation to the annihilator property. This ideal has been studied before in \cite{DKT21, HHS19, HK22} and controls the Gorenstein property. We begin by showing that this ideal also controls the failure of the annihilator property in \Cref{First Section}, when $R$ is Artinian. We then introduce the \textit{faithful trace} of $R$, which plays a similar role in higher dimension.

\begin{prop}\label{trace ideal containment artinian case}
Let $(R,\m,k)$ be an Artinian local ring with $E = E_R(k)$. 
\begin{itemize}
\item[\rm (a)] We have the containments 
    $$\tr(E)(\mathrm{Ann}_R \, \mathrm{Ann}_R\, M)\subseteq \tr(M) \subseteq \mathrm{Ann}_R \, \mathrm{Ann}_R \,M $$
for any finitely generated $R$-module $M$.

\vspace{1mm}

\item[\rm (b)] The canonical trace is
$$\tr(E) = \bigcap \big(\tr(M) :_R (\mathrm{Ann}_R\, \mathrm{Ann}_R\, M)\big),$$
where the intersection ranges over all finitely generated $R$-modules $M$.
\vspace{1mm}

\item[\rm (c)] If $I$ is an ideal such that $I(\ann_R \ann_R M) \subseteq \tr(M)$ for every finitely generated $R$-module $M$, then $I\subseteq \tr(E)$. 
\end{itemize}
\end{prop}

\begin{proof}
As noted, the containment $\tr(M) \subseteq \ann_R \ann_R M$ always holds, hence we need only show the containment $\tr(E)(\mathrm{Ann}_R \, \mathrm{Ann}_R M)\subseteq \tr(M)$ for part (a). As we may extend by linearity, it suffices to show that $s\psi(w) \in \tr(M)$ for any $\psi \in \Hom_R(E,R)$, $s\in \ann_R \ann_R M$, and $w\in E$. Notice that for any such $w\in E$ we have $sw \in \ann_E \ann_R M$. Indeed, for any $r\in \ann_R M$ we have $r(sw) = (rs)w = 0$, hence $sw \in \ann_E \ann_R M$ as claimed. However, recall from \Cref{Artinian canonical module Corollary} that $\ann_E \ann_R M = \tr_E(M)$, and so we may write $sw = \sum \phi_i(x_i)$ for some $\phi_i \in \Hom_R(M,E)$ and $x_i \in M$. By linearity we then have
$$s\psi(w) = \psi(sw) = \sum (\psi\circ \phi_i) (x_i) \in \tr(M)$$
for all $w\in E$, as each $\psi \circ \phi_i \in \Hom_R(M,R)$. Thus we have $\tr(E)(\ann_R \ann_R M) \subseteq \tr(M)$, and hence (a).

For the remaining assertions, write $\I = \bigcap \,\big(\tr(M) :_R (\ann_R \ann_R M)\big)$ to denote the intersection above. From part (a), it follows that $\tr(E) \subseteq \tr(M) :_R (\ann_R \ann_R M)$ for every finitely generated $R$-module $M$, hence $\tr(E) \subseteq \I$. For the reverse containment, take $M=E$, noting that $E$ is finitely generated, as $\mu(E) = r(R)$ \cite[3.2.12(e)]{BH93}. Thus we have
$$\I\subseteq \tr(E) :_R (\mathrm{Ann}_R\, \mathrm{Ann}_R \,E) = \tr(E) :_R R = \tr(E),$$
since $E$ is faithful \cite[3.2.12(e)]{BH93}, which shows (b). Lastly, (c) follows immediately from (b).
\end{proof}

With this, we offer another proof of \Cref{double annihilator thm} in the Artinian case, yielding a partial converse to \Cref{LP Prop double annihilator}.

\begin{cor}\label{Alt proof of double annihilator}
For $(R,\m,k)$ an Artinian local ring, $R$ is Gorenstein if and only if $\tr(M) =\ann_R \ann_R M$ for every finitely generated $R$-module $M$.
\end{cor}

\begin{proof}
As before, write $E=E_R(k)$. If $R$ is Gorenstein, then $E \cong R$ and so $\tr(E) = R$ by \cite[2.8(iii)]{Lindo17}. It then follows that $\tr(M) =\ann_R \ann_R M$ for any finitely generated $M$ by part (a) of \Cref{trace ideal containment artinian case}. Conversely, if $\tr(M) =\ann_R \ann_R M$ for all such $M$, it follows that $\tr(E) = R$ from part (c) of \Cref{trace ideal containment artinian case}. Thus by \cite[2.8(iii)]{Lindo17}, it follows that $E$ has a free summand. However, recall that $\End_R(E)\cong R$ \cite[3.3.11]{BH93}, hence $E$ is indecomposable. Thus we must have $E\cong R$, and so $R$ is Gorenstein. 
\end{proof}

We note that the argument above showing that $R$ is Gorenstein if and only if $\tr(\omega) =R$ holds more generally for a Cohen--Macaulay local ring of any dimension, see also \cite[2.1]{HHS19}. With this, Herzog, Hibi, and Stamate introduced the following notion in \cite{HHS19}.

\begin{defn}[{\cite[2.2]{HHS19}}]
A Cohen--Macaulay local ring $(R,\m)$ with canonical module $\omega$ is said to be \textit{nearly Gorenstein} if $\m\subseteq\tr(\omega)$. 
\end{defn}

With this and the discussion above, it follows that Gorenstein rings are nearly Gorenstein, hence this is the weaker notion. In particular, if $R$ is Artinian and nearly Gorenstein, \Cref{trace ideal containment artinian case} shows that the trace ideal $\tr(M)$ of any finitely generated module $M$ is tightly contained in and close to the double annihilator.

\begin{cor}\label{nearly Gorenstein tight}
If $(R,\m)$ is an Artinian local nearly Gorenstein ring, then $\m (\ann_R \ann_R M) \subseteq \tr(M)\subseteq \ann_R \ann_R M$ for every finitely generated $R$-module $M$. In particular, for any faithful module $M$, either $\tr(M) = \m$ or $\tr(M) = R$, with the latter case if and only if $M$ has a free summand. 
\end{cor}

Along these lines, Herzog, Hibi, and Stamate also introduced the following invariant in \cite{HHS19}.

\begin{defn}
For $(R,\m)$ a local ring with canonical module
$\omega$ which is Gorenstein locally on the punctured spectrum $\spec(R)\setminus\{\m\}$, the \textit{residue} of $R$ is
$$\res(R) = \lambda(R/\tr(\omega)).$$
\end{defn}

Here the assumption that $R$ is Gorenstein on $\spec(R)\setminus\{\m\}$ ensures that $\tr(\omega)$ is $\m$-primary \cite[2.1]{HHS19}, hence $\res(R)$ is finite. Notice that $R$ is Gorenstein if and only if $\res(R) = 0$, and $R$ is nearly Gorenstein if and only if $\res(R) \leq 1$. Thus this figure measures the failure of the Gorenstein property through the canonical trace. One observation is that the residue can be realized by faithful modules.

\begin{cor}\label{residue max}
For $(R,\m,k)$ an Artinian local ring, the residue is $\res(R) = \max\{\lambda(R/\tr(M))\,|\,\text{$M$ faithful}\}$.    
\end{cor}

\begin{proof}
If $M$ is faithful, then \Cref{trace ideal containment artinian case} shows that $\tr(E) \subseteq \tr(M)$ where $E=E_R(k)$. Hence it follows that $\lambda(R/\tr(M)) \leq \lambda (R/\tr(E))$. As $E$ is itself faithful, it follows that the canonical module $E$ gives the maximum length, and the claim follows.
\end{proof}

By \Cref{residue max}, the residue measures the largest failure of the equality $\tr(M) = \ann_R \ann_R M$ among faithful modules, as $\ann_R \ann_R M = R$ in this case. With this, we give a handful of examples showing this failure can be made arbitrarily large, when the bounds on $\res(R)$ are sharp. Before we establish these bounds, we make a brief observation. The following lemma relating trace ideals to the socle of a local ring is well known, see \cite[3.1]{Kumashiro23} and \cite[4.15]{PRG21}, but we include a short proof for completeness.

\begin{lemma}\label{Socle Lemma}
Let $(R,\m,k)$ be a local ring. For any nonzero finitely generated $R$-module $M$, we have $\soc(R) \subseteq \tr(M)$.   
\end{lemma}

\begin{proof}
If $\depth R>0$, then $\soc(R) = 0$ and the containment holds. Thus we may assume that $\depth R=0$ throughout. For any nonzero $s \in \soc(R)$, notice that $\m \subseteq  \ann_R s$ and also $\ann_R s \neq R$, as $s\neq 0$. Hence $\m = \ann_R s$, and so $Rs \cong R/\ann_R s =R/\m =k$. As $M \neq 0$, we have
$M/\m M \neq 0$ by Nakayama's lemma, hence there is a surjection $M/\m M \rightarrow k$. Taking the composition of the maps $M \rightarrow M/\m M \rightarrow k \cong Rs$, we obtain a map $\varphi \in \Hom_R(M,R)$ with $s\in \im \varphi$, and so $s\in \tr(M)$.
\end{proof}

Combining this observation with \Cref{residue max}, for an Artinian ring $R$, we have 
$$\lambda(R/\tr(M)) \leq \lambda (R/\tr(E)) \leq \lambda(R/\soc(R))$$
and so 
\begin{equation}\label{residue bounds}
\lambda(R/\tr(M)) \leq \res(R) \leq \lambda(R) - r(R)
\end{equation}
for any faithful $R$-module $M$, where $r(R)$ denotes the \textit{type} of $R$ \cite[1.2.15]{BH93}. We now offer some examples to show how the residue of $R$ can sit between these bounds, and what this implies for the gap between $\tr(M)$ and $\ann_R \ann_R M$.

\begin{ex}\label{first ex}
Let $(R,\m,k)$ be an Artinian local ring with $\m^2=0$ and embedding dimension $\mu(\m) \geq 2$, and write $E=E_R(k)$. Notice that $\soc(R) = \m$, hence $r(R) = \mu(\m) \geq 2$ and so $R$ is not Gorenstein. However, by \Cref{Socle Lemma} we have $\m\subseteq \tr(E)$, and so $\tr(E) = \m$ as $R$ is not Gorenstein, hence $\res(R) =1$, which agrees with the upper bound $\lambda(R) - r(R) = 1$ in \eqref{residue bounds}. Thus $R$ is nearly Gorenstein and, by \Cref{Socle Lemma} once more, for every nonzero finitely generated $R$-module $M$, we have either $\tr(M) = \m$ or $\tr(M) = R$, with the latter case if and only if $M$ has a free summand \cite[2.8(iii)]{Lindo17}. With this, the equality $\tr(M) = \ann_R \ann_R M$ holds if and only if $M$ is not faithful, or $M$ is faithful and has a free summand.
\end{ex}

We note that both the type $r(R)$ and residue $\res(R)$ of a Cohen--Macaulay local ring $R$ measure how far it is from being Gorenstein. Indeed, recall that $R$ is Gorenstein if and only if $r(R)=1$ and is also Gorenstein if and only if $\res(R) =0$. However, the residue can sometimes be more sensitive to the Gorenstein property, as the previous example shows. In \Cref{first ex}, the type of $R$ may be taken to be arbitrarily large, yet the residue is still small, detecting that $R$ is close to Gorenstein. Conversely, the next example shows that the opposite can also occur, namely that the residue can be made large compared to the type.

\begin{ex}\label{second ex}
Let $S=k[x,y]$ and let $R=S/(x,y)^n$ for $n\geq 2$, with maximal ideal $\m = (x,y)R$. Notice that $\soc(R) = \m^{n-1}$, hence $R$ is not Gorenstein as $r(R) = n\geq 2$. Notice that $R$ has a graded Hilbert--Burch resolution \cite[20.15]{Eisenbud},
$$0\rightarrow S^{n}(-n-1)\overset{\varphi_1}{\longrightarrow} S^{n+1}(-n) \overset{\varphi_0}{\longrightarrow}S\rightarrow R \rightarrow 0,$$
where
\[
\varphi_1= \left[
\begin{array}{cccccc}
    y &  \\[1ex]
     -x& y\\
     &-x &\ddots\\
     & &  \ddots & y\\[1ex]
     & & &  -x
\end{array}
\right]
\quad\quad \text{and} \quad\quad \varphi_0 = \begin{bmatrix}
x^n&x^{n-1}y &\cdots & y^n    
\end{bmatrix}.
\]
Writing $E=E_R(k)$, it follows from \cite[3.2]{HHS19} that $\tr(E)$ is generated by the entries of $\ker (\varphi_1 \otimes_S R)$. From the shape of $\varphi_1$ above, it is not difficult to see that this kernel is precisely $(R_{n-1})^n$, hence $\tr(E) = \m^{n-1}$. Thus the residue is $\res(R) = \lambda(R/\m^{n-1}) = 1+2+\cdots+(n-1) = \frac{n(n-1)}{2}$, by counting the monomial basis elements in each degree. Moreover, this agrees with the upper bound in \eqref{residue bounds}, as $\lambda(R) - r(R) = \frac{n(n+1)}{2} - n = \frac{n(n-1)}{2}$.
 Additionally, by \Cref{trace ideal containment artinian case}, for any finitely generated $R$-module $M$ we have
$\m^{n-1}(\ann_R \ann_R M) \subseteq \tr(M) \subseteq
\ann_R \ann_R M$, with lower bound attained by $M = E$.
\end{ex}


\subsection{Faithful trace}
As noted, the containments in \Cref{trace ideal containment artinian case} are particularly sharp when $M$ is faithful, as then $\tr(E) \subseteq \tr(M)$. For instance, \Cref{nearly Gorenstein tight} shows that over an Artinian nearly Gorenstein ring, either $\tr(M) = \m$ or $\tr(M) = R$ for every faithful module $M$. Hence faithful modules carry information on both the ring and its canonical trace. In particular, $\tr(E)$ is actually determined by these additional traces.

\begin{prop}\label{tr(E) intersection}
Let $(R,\m,k)$ be an Artinian local ring and write $E=E_R(k)$. Then 
$$\tr(E) = \bigcap \, \tr(M),$$
where the intersection ranges over all finitely generated faithful $R$-modules $M$.
\end{prop}

\begin{proof}
From \Cref{trace ideal containment artinian case}, it follows that $\tr(E) \subseteq \tr(M)$ for any faithful $M$, hence $\tr(E) \subseteq \bigcap \tr(M)$. The reverse containment then follows as $E$ is itself a faithful $R$-module.
\end{proof}

With this, we obtain a simple proof of what is a likely well-known fact. 

\begin{cor}
An Artinian local ring $R$ is Gorenstein if and only if every finitely generated faithful $R$-module has a free summand.
\end{cor}

\begin{proof}
As noted in the discussion following \Cref{Alt proof of double annihilator}, $R$ is Gorenstein if and only if $\tr(E)=R$. From \Cref{tr(E) intersection} this is equivalent to $\tr(M)=R$ for every faithful module $M$, i.e. every such $M$ has a free summand \cite[2.8(iii)]{Lindo17}.
\end{proof}

Motivated by the description of $\tr(E)$ in \Cref{tr(E) intersection} and how $\tr(E)$ captures the Gorenstein property when it is the unit ideal, we seek an analogue in higher dimension. Unfortunately, intersecting traces over all faithful modules is too coarse in higher dimension to achieve a similar result. For instance, if $R$ is a regular local ring with $\dim R\geq 2$, then $\m$ is faithful and also $\tr(\m) = \m$ by \Cref{dim 2 prop}. Hence such an intersection is proper in this case, even though $R$ is Gorenstein.

Instead we restrict to faithful maximal Cohen--Macaulay modules, noting these modules are free over regular local rings, and also that any nonzero module is maximal Cohen--Macaulay when $\dim R=0$. A similar intersection of trace ideals, ranging over maximal Cohen--Macaulay modules, was studied by P\'erez and R.G. in \cite[\textsection 4]{PRG21}. However, as we will see, the additional faithfulness condition allows this construction to detect more of the structure of $R$. With this we introduce the following notion.

\begin{defn}\label{faithful trace defn}
Let $(R,\m)$ be a Cohen--Macaulay local ring. We define the \textit{faithful trace} of $R$ as
$$\ftr(R) = \bigcap \tr(M),$$
where the intersection ranges over all finitely generated faithful maximal Cohen--Macaulay $R$-modules. 
\end{defn}

When $\dim R =0$, every nonzero $R$-module is maximal Cohen--Macaulay, hence \Cref{tr(E) intersection} shows that $\ftr(R) = \tr(E)$, which controls the Gorenstein property. In general, if $R$ has a canonical module $\omega$, then $\omega$ is faithful and maximal Cohen--Macaulay \cite[3.3.11]{BH93}, hence $\ftr(R) \subseteq \tr(\omega)$. Thus the faithful trace is a refinement of the canonical trace, and detects stronger conditions. Indeed, the following result may be viewed as a higher-dimensional analogue of \Cref{double annihilator thm}.

\begin{thm}\label{ftr unit ideal}
For $(R,\m,k)$ a Cohen--Macaulay local ring, we have $\ftr(R) = R$ if and only if $R$ is Artinian Gorenstein or $R$ is a regular local ring.    
\end{thm}

\begin{proof}
If $\dim R=0$, then $\ftr(R) = \tr(E)$ by \Cref{tr(E) intersection}, and the discussion following \Cref{Alt proof of double annihilator} shows $R$ is Gorenstein if and only if $\tr(E) =R$. Hence we may assume that $\dim R>0$ throughout. If $R$ is a regular local ring, then every maximal Cohen--Macaulay module is free by the Auslander--Buchsbaum formula \cite[19.9]{Eisenbud}. Hence $\tr(M) = R$ for any such module by \cite[2.8(iii)]{Lindo17}, and so $\ftr(R)=R$.

Conversely, with $\dim R>0$ as before, assume that $\ftr(R) =R$ and let
\begin{equation}
   F_{\bullet}:\, \,\,\cdots \rightarrow R^{\beta_2} \rightarrow R^{\beta_1}\rightarrow R^{\beta_0}\rightarrow k\rightarrow 0
\end{equation}
be a minimal free resolution of $k$. Write $\syz^d(k)$ to denote the $d$th syzygy of $k$, where $d=\dim R$, and notice that $\syz^d(k) \neq 0$ as the projective dimension of $k$ is either $d$ or infinite \cite[19.9]{Eisenbud}. By repeatedly applying the depth lemma \cite[1.2.9]{BH93}, it follows that $\syz^d(k)$ is maximal Cohen--Macaulay. Moreover, we claim that $\syz^d(k)$ is faithful as well. 

As $\depth R>0$, we note that $\m \notin \ass(R)$. Hence locally at any associated prime $\p\in \ass(R)$, $k$ vanishes and so $(F_\bullet)_\p$ splits. With this, it follows that the syzygies of $F_{\bullet}$ are locally free. In particular, $(\syz^d(k))_\p$ is free of rank $r= \beta_{d-1} - \beta_{d-2} + \cdots \pm \beta_0$, by additivity of rank on exact sequences, noting that $r$ does not depend on $\p$. Notice that if $r=0$, then $(\syz^d(k))_\p = 0$ for all $\p\in \ass(R)$. However, as $\syz^d(k)$ is a syzygy, we have $\ass(\syz^d(k)) \subseteq \ass(R)$, and so the condition $r=0$ implies $\ass(\syz^d(k)) = \emptyset$, which is impossible as $\syz^d(k)\neq 0$. Thus $(\syz^d(k))_\p$ is free of positive rank.

With this observation, we have $\ann_{R_\p} (\syz^d(k))_\p =0$ for all $\p \in \ass(R)$. However, since annihilators localize, it follows that $(\ann_R \syz^d(k))_\p =0$ for all $\p \in \ass(R)$. The previous argument shows that an ideal vanishing at all associated primes must be zero, hence $\ann_R \syz^d(k) =0$, and so $\syz^d(k)$ is indeed faithful. Now since $R=\ftr(R) \subseteq \tr(\syz^d(k))$, it follows that $\syz^d(k)$ has a free summand by \cite[2.8(iii)]{Lindo17}. However, by \cite[1.3]{Dutta87} it then follows that $R$ is a regular local ring.
\end{proof}

\begin{rem}\label{PRG remark}
We note that the statement of \Cref{ftr unit ideal} is similar to work of P\'erez and R.G. \cite[4.14]{PRG21}, where the intersection of the traces of all maximal Cohen--Macaulay modules is shown to be $\m$-primary for a non-regular domain $R$ with finite Cohen--Macaulay representation type (not to be confused with the type $r(R)$ from before). Over a domain, every nonzero maximal Cohen--Macaulay module is faithful, and so $\ftr(R)$ agrees with this intersection. However, \Cref{ftr unit ideal} requires neither that $R$ be a domain nor have finite Cohen--Macaulay type, and without the faithfulness condition such an intersection may vanish \cite[5.6, 5.7]{PRG21}.
\end{rem}

It is well known that a Cohen--Macaulay local ring is regular if and only if every maximal Cohen--Macaulay module is free, which follows from the Auslander--Buchsbaum--Serre theorem \cite[2.2.7]{BH93}. With \Cref{ftr unit ideal}, one is able to quickly weaken this condition in positive dimension. Although the following may be known to experts, the author was unable to find a reference in the literature, hence we present it as a corollary.

\begin{cor}
Let $(R,\m)$ be a Cohen--Macaulay local ring with $\dim R >0$. Then $R$ is regular if and only if every faithful maximal Cohen--Macaulay module has a free summand.
\end{cor}

While \Cref{ftr unit ideal} characterizes when the faithful trace is as large as possible, it is natural to ask how to compute $\ftr(R)$ in general. Following \Cref{tr(E) intersection}, we have $\ftr(R) = \tr(E)$ when $\dim R=0$. In this direction, we show that the faithful trace coincides with another notable ideal when $\dim R =1$. Recall that the \textit{conductor} of a domain $R$ is $\mathfrak{c}(R) = R:_R\overline{R}$, where $\overline{R}$ denotes the integral closure of $R$ in its field of fractions. 

\begin{prop}\label{dim 1 ftr = conductor}
For $(R,\m)$ a local domain of dimension one, we have $\ftr(R) =\c(R)$.
\end{prop}

\begin{proof}
First note that $R$ is Cohen--Macaulay and also every nonzero finitely generated torsion-free $R$-module is faithful and maximal Cohen--Macaulay. By \cite[4.19]{PRG21}, we have $\mathfrak{c}(R) \subseteq \tr(M)$ for every such module $M$, and so we have $\c(R) \subseteq \ftr(R)$. 

For the reverse containment, let $x\in \overline{R}$ be an element in the closure of $R$. As $x$ is integral over $R$, we have that $R[x]$ is finite as an $R$-module \cite[5.1]{AM}. Moreover, $R[x]$ is torsion-free as it is a subring of the field of fractions, hence $R[x]$ is faithful and maximal Cohen--Macaulay. With this, it follows that
$$\c(R) = \bigcap_{x\in \overline{R}} (R:_RR[x]) = \bigcap_{x\in \overline{R}} \tr(R[x])$$
where the first equality follows from an elementary property of colons and the second follows from \cite[2.4(2)]{KT19}. Now since $\ftr(R) \subseteq \tr(R[x])$ for every $x\in \overline{R}$, it follows that $\ftr(R) \subseteq \c(R)$, and so $\ftr(R) =\c(R)$.
\end{proof}


\section{Further questions}
We conclude with a couple of brief questions related to the faithful trace.



\begin{quest}
By \Cref{tr(E) intersection} and \Cref{dim 1 ftr = conductor}, the faithful trace coincides with notable ideals in low dimension. Namely, we have $\ftr(R) = \tr(E)$ when $\dim R =0$, and $\ftr(R) = \c(R)$ when $R$ is a domain with $\dim R=1$. With this, can $\ftr(R)$ be identified with other notable ideals attached to $R$ in higher dimension? For instance, in light of \Cref{ftr unit ideal}, one may also ask whether $V(\ftr(R))$ coincides with the \textit{singular locus} of $R$, under certain hypotheses. 
\end{quest}

\begin{quest}
As noted in \Cref{residue max}, for an Artinian local ring $R$, the residue $\res(R)$ is the maximum value of $\lambda(R/\tr(M))$ among all faithful modules $M$, and this maximum is attained by the canonical module $E=E_R(k)$. Since \Cref{tr(E) intersection} shows that $\tr(E) = \ftr(R)$ in this setting, we ask the following question when $\dim R>0$. In light of the faithful trace, can one produce a similar figure $\max\{e(R/\tr(M))\}$ ranging over all faithful maximal Cohen--Macaulay modules, with Hilbert--Samuel multiplicity in place of length in higher dimension, which detects similar conditions? Moreover, is the maximum achieved by the faithful trace $\ftr(R)$?
\end{quest}


\section*{Acknowledgements}

The author would like to thank Souvik Dey for a helpful correspondence which led to the proof of \Cref{dim 1 ftr = conductor}, which was posed as a question in an earlier draft.


\end{document}